\documentclass[11pt,a4paper,reqno]{amsart}
\usepackage[a4paper,margin=25mm,headheight=15pt]{geometry}
\usepackage{amsmath,amssymb,amsthm}
\usepackage[T1]{fontenc}
\usepackage{lmodern}
\usepackage{graphicx}
\usepackage{ifpdf}
\ifpdf
  \usepackage{epstopdf}
\fi
\usepackage{microtype}
\usepackage[hidelinks]{hyperref}

\numberwithin{equation}{section}
\theoremstyle{plain}
\newtheorem{theorem}{Theorem}[section]
\theoremstyle{remark}
\newtheorem{remark}{Remark}[section]

\title[Longest-edge bisection and the maximum angle condition]{The Longest-Edge Bisection Algorithm Can Violate the Maximum Angle Condition for Tetrahedral Finite Elements}
\author[S. Korotov]{Sergey Korotov}
\address{Department of Business and Mathematics, M\"alardalen University, Box 883, 721 23 V\"aster\aa s, Sweden}
\email{sergey.korotov@mdu.se}
\author[M. K\v{r}\'{i}\v{z}ek]{Michal K\v{r}\'{i}\v{z}ek}
\address{Institute of Mathematics, Czech Academy of Sciences, \v{Z}itn\'a 25, 115 67 Prague 1, Czech Republic}
\email{krizek@math.cas.cz}
\thanks{Corresponding author: Sergey Korotov, sergey.korotov@mdu.se}
\date{}
\hypersetup{
  pdftitle={The Longest-Edge Bisection Algorithm Can Violate the Maximum Angle Condition for Tetrahedral Finite Elements},
  pdfauthor={Sergey Korotov and Michal Krizek}
}

\begin{document}

\begin{abstract}
An explicit one-parameter infinite family of tetrahedra is presented for which classical longest-edge bisection admits a special two-step recurrence. After two bisections and relabelling the vertices, the selected descendant is similar to a member of the same family, with the parameter divided by two. Successive refinement steps produce a recurrent subsequence of degenerating tetrahedra although, at every recurrent two-step state, all six edge lengths remain uniformly comparable with the diameter of the corresponding tetrahedron. In particular, on this recurrent subsequence a facial angle tends to $\pi$, so the maximum angle condition is violated. The degeneration is therefore of maximum-angle type rather than of vanishing-edge-ratio type. This gives another elementary two-step LEB degeneration mechanism. In the earlier two-step counterexample the exhibited maximum-angle failure occurs at intermediate descendants, whereas here it occurs in the recurrent states themselves. Our construction is also compared with Zhang-type degeneration under red refinement and with edge stagnation under largest-dihedral-angle bisection.
\end{abstract}

\maketitle
\enlargethispage{3pt}

\section{Introduction}

The longest-edge bisection (LEB) algorithm is a widely used refinement technique, since it can be implemented easily in arbitrary space dimension. For a given face-to-face simplicial partition of a bounded polytopic domain, one selects an edge of maximal length and chooses its midpoint. In the event of a tie, any longest edge may be selected. Every simplex containing this edge is then bisected into two child subsimplices by the hyperplane passing through the midpoint and all vertices that are not contained in the selected edge. In this way one obtains again a face-to-face simplicial partition, which is locally refined. Repetition of LEB produces tetrahedra whose diameters tend to $0$.

For planar triangulations, the LEB algorithm divides the largest angle of a selected triangle, namely the angle opposite to its longest edge, by the median to that edge. For numerical difficulties caused by large angles, see, e.g., \cite[p.~68]{BrandtsKorotovKrizek2020}. In \cite[p.~428]{HannukainenKorotovKrizek2010} it is proved that if $\overline{\alpha}$ is the minimum angle of all triangles in an initial triangulation, then all angles generated after finitely many LEB steps are not smaller than $\overline{\alpha}/2$. Hence the so-called minimum angle condition is satisfied. Consequently, the weaker maximum angle condition is satisfied as well; see also \cite{KorotovKrizek2025}. The maximum angle condition guarantees the optimal interpolation order of linear simplicial finite elements in the Sobolev $W^{1,\infty}$-norm; see, e.g., \cite[p.~37]{BrandtsKorotovKrizek2020}.

Recall from \cite{BrandtsKorotovKrizek2020} that the \emph{minimum angle condition} for families of tetrahedral face-to-face partitions means that all dihedral angles between faces and all facial angles are greater than or equal to a universal constant $\alpha_0>0$. The \emph{maximum angle condition} means that all these angles are less than or equal to a universal constant $\gamma_0<\pi$.

In this paper we show that for tetrahedral elements the LEB algorithm may violate the maximum angle condition. In particular, we introduce a special one-parameter family of tetrahedra for which successive LEB steps produce a sequence of nested tetrahedra whose recurrent states already have facial angles tending to $\pi$. This point distinguishes the present construction from the earlier two-step counterexample \cite{Korotov2026LEB}: there the exhibited maximum-angle failure occurs in the intermediate descendants, while the recurrent tetrahedra themselves exhibit a wedge-type minimum-angle degeneration. Here the recurrent tetrahedra undergo a spade-type maximum-angle degeneration while all six recurrent edge lengths remain uniformly comparable with the diameter; for the classical wedge/spade terminology, see \cite{ChengEtAl2000,Edelsbrunner2000}. It is well known that finite elements which do not satisfy the maximum angle condition may fail to preserve their optimal interpolation order; see \cite[p.~40]{BrandtsKorotovKrizek2020}.

\section{Definition of the family of tetrahedra to be analyzed}

For a given parameter $t\in(0,1/2)$, consider the tetrahedron
\[
T(t)=\operatorname{conv}\{A,B,C,D\},
\]
where
\[
A=(0,0,0),\qquad B=(1,0,0),
\]
\[
C=\left(\frac14,\frac{\sqrt7}{4},0\right),\qquad
D=\left(\frac12,0,\sqrt t\right).
\]
Its six squared edge lengths are
\[
\begin{aligned}
AB^2&=1, & AC^2&=\frac12, & AD^2&=\frac14+t,\\
BC^2&=1, & BD^2&=\frac14+t, & CD^2&=\frac12+t.
\end{aligned}
\]
Thus, in this order, the corresponding squared-edge vector is
\begin{equation}\label{eq:x}
x(t)=\left(1,\frac12,\frac14+t,1,\frac14+t,\frac12+t\right).
\end{equation}
Since $0<t<1/2$, the two longest edges forming the isosceles triangular base $ABC$ are exactly
\[
AB=BC=1.
\]
Hence either is admissible under classical longest-edge bisection. We choose $AB$.

\begin{figure}[ht]
\centering
\includegraphics[width=8.855cm]{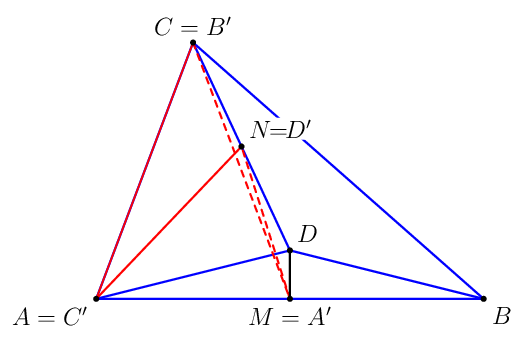}
\caption{The tetrahedron $ABCD$, its child $AMCD$, and its grandchild $AMCN$, where $M$ and $N$ are the midpoints of $AB$ and $CD$, respectively.}
\label{fig:Tt}
\end{figure}

\section{The two-step recurrence}

Let $M$ be the midpoint of $AB$,
\[
M=\left(\frac12,0,0\right),
\]
and retain the child (see Figure~\ref{fig:Tt})
\[
S(t)=\operatorname{conv}\{A,M,C,D\}.
\]
Its squared edge lengths are
\[
AM^2=\frac14,\qquad AC^2=\frac12,\qquad AD^2=\frac14+t,
\]
\[
MC^2=\frac12,\qquad MD^2=t,\qquad CD^2=\frac12+t.
\]
Consequently,
\[
CD^2=\frac12+t>\frac12
\]
and
\[
CD^2-AD^2=\frac14.
\]
Therefore, $CD$ is the unique longest edge of $S(t)$.

Let $N$ be the midpoint of $CD$,
\[
N=\left(\frac38,\frac{\sqrt7}{8},\frac{\sqrt t}{2}\right),
\]
bisect $CD$, and set
\[
T_1=\operatorname{conv}\{A,M,C,N\}.
\]
Relabel its vertices by (see Figure~\ref{fig:Tt})
\[
A'=M,\qquad B'=C,\qquad C'=A,\qquad D'=N.
\]
A direct calculation gives
\[
\begin{aligned}
A'B'^2&=\frac12, & A'C'^2&=\frac14,
& A'D'^2&=\frac18+\frac t4,\\
B'C'^2&=\frac12, & B'D'^2&=\frac18+\frac t4,
& C'D'^2&=\frac14+\frac t4.
\end{aligned}
\]
Hence, according to \eqref{eq:x}, $T_1$ corresponds to the vector
\begin{equation}\label{eq:recvec}
\left(\frac12,\frac14,\frac18+\frac t4,
\frac12,\frac18+\frac t4,\frac14+\frac t4\right)
=\frac12 x\left(\frac t2\right).
\end{equation}
Since $t>0$, all tetrahedra appearing in this two-step construction are nondegenerate; in particular, $T_1$ and $T(t/2)$ are nondegenerate. Equality \eqref{eq:recvec} of the six corresponding squared edge lengths therefore uniquely determines the congruence class of the tetrahedron.
Since squared lengths are multiplied by $1/2$, lengths are multiplied by $1/\sqrt2$.
Thus we have the following congruence:
\begin{equation}\label{eq:rec}
T_1\cong \frac1{\sqrt2}\,T\left(\frac t2\right)
\end{equation}
after two longest-edge bisections and the above relabelling.

Repeating \eqref{eq:rec}, for a given $t_0\in(0,1/2)$, the nested branch begins, up to the indicated similarity factors,
\[
\begin{aligned}
T(t_0)&\longrightarrow S(t_0)
\longrightarrow 2^{-1/2}T(t_0/2)
\longrightarrow 2^{-1/2}S(t_0/2)\\
&\longrightarrow 2^{-1}T(t_0/4)
\longrightarrow 2^{-1}S(t_0/4)
\longrightarrow 2^{-3/2}T(t_0/8)
\longrightarrow\cdots .
\end{aligned}
\]
Thus, after $2n$ bisections, one obtains a recurrent tetrahedron $T_n$ satisfying
\begin{equation}\label{eq:iter}
T_n\cong 2^{-n/2}T\left(\frac{t_0}{2^n}\right),
\qquad n=0,1,2,3,\ldots.
\end{equation}
The even phases of the branch are therefore recurrent $T$-states, whereas the odd phases are the intermediate $S$-states.

\section{Degeneration}

Now we will construct infinitely many infinite sequences of degenerating tetrahedra simpler than that in \cite{AdiprasitoKalmanovichSolomon2026}. Indeed, every $t_0\in(0,1/2)$ generates an infinite branch through the recurrence above. To describe its degeneration, first note that for every $t\in(0,1/2)$,
\[
\operatorname{diam}T(t)=1.
\]
Moreover, $ADB$ is an isosceles triangular face, and
\[
AD^2=BD^2=\frac14+t>\frac14,
\]
while the other edges $e$ have squared lengths $1/2$, $1$, or $1/2+t$. Therefore,
\begin{equation}\label{eq:edgeratio}
\frac{\min_{e\subset T(t)}|e|}{\operatorname{diam}T(t)}>\frac12,
\end{equation}
and the lower bound $1/2$ is sharp, being attained in the limit as $t\downarrow0$.

The volume of $T(t)$ can be calculated from the determinant of $B-A$, $C-A$, and $D-A$:
\begin{equation}\label{eq:vol}
\operatorname{vol}T(t)
=\frac1{3!}
\det\begin{pmatrix}
1&0&0\\[1mm]
\frac14&\frac{\sqrt7}{4}&0\\[1mm]
\frac12&0&\sqrt t
\end{pmatrix}
=\frac{\sqrt{7t}}{24}.
\end{equation}
Since $\operatorname{diam}T(t)=1$,
\begin{equation}\label{eq:q}
\frac{\operatorname{vol}T(t)}{(\operatorname{diam} T(t))^3}
=\frac{\sqrt{7t}}{24}\longrightarrow0
\qquad (t\to0).
\end{equation}

After two bisections, the volume of each recurrent tetrahedron is reduced by a factor of $4$, whereas its longest edge is shortened by a factor of $\sqrt2$. Hence, for the recurrent descendants \eqref{eq:iter}, we have
\begin{equation}\label{eq:qn}
\frac{\operatorname{vol}T_n}{(\operatorname{diam} T_n)^3}
=\frac{\sqrt{7(t_0/2^n)}}{24}
=\frac{\sqrt{7t_0}}{24\cdot 2^{n/2}}
\longrightarrow0.
\end{equation}
Thus the dimensionless volume-to-diameter ratio
$\operatorname{vol}T/(\operatorname{diam} T)^3$ is multiplied by exactly
$1/\sqrt2$ after every two bisections.

For completeness, the diameters of the entire nested branch, including the intermediate
one-step descendants, also tend to zero. Put, for $n=0,1,2,\ldots$,
\[
t_n=\frac{t_0}{2^n},\qquad s_n=2^{-n/2}.
\]
After $n$ completed two-step cycles the recurrent tetrahedron $T_n$ is congruent to
$s_nT(t_n)$, so its diameter is $s_n$. During the next cycle, after the first bisection,
the selected child has diameter
\[
s_n\sqrt{\frac12+t_n}<s_n,
\]
and after the second bisection the diameter is $s_{n+1}=s_n/\sqrt2$. Hence the
diameter tends to zero at every level of the branch.

The limit in \eqref{eq:qn} also directly rules out the following simplex shape-regularity
condition. Indeed, let $r(T)$ denote the inradius of any tetrahedron $T$ and suppose that
$\operatorname{diam}(T)/r(T)\le C$ holds uniformly. Then the inscribed ball gives
\[
\operatorname{vol}T\ge \frac{4\pi}{3}(r(T))^3
\ge \frac{4\pi}{3C^3}(\operatorname{diam} T)^3,
\]
contradicting \eqref{eq:qn}.

The geometry of the degeneration is also transparent. As $t\to0$,
\[
D\to\left(\frac12,0,0\right),
\]
the midpoint of $AB$. In the triangular face $ABD$,
\[
AD^2=BD^2=\frac14+t,\qquad AB^2=1,
\]
so the cosine rule yields
\begin{equation}\label{eq:angle}
\cos\angle ADB
=\frac{AD^2+BD^2-AB^2}{2AD\,BD}
=\frac{4t-1}{4t+1}\longrightarrow-1.
\end{equation}
Consequently,
\begin{equation}\label{eq:anglelimit}
\angle ADB\longrightarrow\pi.
\end{equation}
Thus the recurrent tetrahedra flatten while their six edge lengths remain uniformly comparable. In particular, the maximum angle condition is violated already on the recurrent subsequence, not merely at intermediate one-step descendants.

\begin{remark}
The uniform edge-ratio bound \eqref{eq:edgeratio} refers to the recurrent sequence of tetrahedra obtained after every two bisections. The intermediate child $S(t)$ has the edge $MD=\sqrt t$, so no claim of a uniform edge-ratio bound is made for every single tetrahedron along the branch. A degenerating recurrent subsequence is sufficient to disprove a universal shape-regularity guarantee for the LEB algorithm applied to face-to-face partitions of polytopic domains.
\end{remark}

\section{Main statement}

The above formulas \eqref{eq:rec}, \eqref{eq:q}, and \eqref{eq:edgeratio} lead to the following theorem.

\begin{theorem}
Let $t_0\in(0,1/2)$. There exists an infinite branch of classical tetrahedral longest-edge bisections such that, after every two bisections, the recurrent descendant $T_n$ satisfies
\[
T_n\cong 2^{-n/2}T\left(\frac{t_0}{2^n}\right),
\qquad n=0,1,2,3,\ldots.
\]
Its diameters tend to zero and
\[
\frac{\operatorname{vol}T_n}{(\operatorname{diam} T_n)^3}\to0.
\]
At the same time,
\[
\frac{\min_{e\subset T_n}|e|}{\operatorname{diam}T_n}>\frac12
\]
for every $n$. Moreover, under the natural relabelling of each recurrent state as a scaled copy of $T(t_0/2^n)$, the facial angle corresponding to $\angle ADB$ tends to $\pi$. Hence the branch is not shape regular and violates the maximum angle condition already on the recurrent two-step subsequence, although every tetrahedron in that subsequence has all six edge lengths uniformly comparable with its diameter.
\end{theorem}

At the beginning of each two-step cycle there is a two-way longest-edge tie, corresponding to $AB=BC$. Once $AB$ is selected, in the second bisection step the edge $CD$ is uniquely longest. Thus the construction is an elementary counterexample for classical LEB with admissible tie choices.

The branch can also be realized in a sequence of face-to-face partitions, as in \cite{Korotov2026LEB}. Start with a finite conforming partition containing $T(t_0)$ (for instance, the partition consisting of $T(t_0)$ alone). Suppose the next prescribed branch edge has length $L$. Bisect globally longest mesh edges of length greater than $L$, together with all incident tetrahedra. These operations leave the current branch tetrahedron unchanged. If $UV$ is a globally longest edge of length $c$ and $M=(U+V)/2$, then for any other vertex $W$ of an incident tetrahedron,
\[
|WM|^2=\frac{|WU|^2+|WV|^2}{2}-\frac{c^2}{4}\leq\frac{3c^2}{4}.
\]
Thus all new edges have length at most $qc$, where $q=\sqrt{3}/2<1$. Starting with any finite mesh of maximum edge length $H$, only finitely many bisections are needed to remove all edges longer than $qH$, since no new edge exceeds $qH$. Repeating this argument finitely many times shows that the waiting stage with threshold $L>0$ terminates. When the global maximum is $L$, select the prescribed edge and retain the prescribed child. Iteration gives face-to-face partitions containing the entire degenerating branch at selected refinement levels.

\begin{figure}[htbp]
\centering
\includegraphics[width=\textwidth]{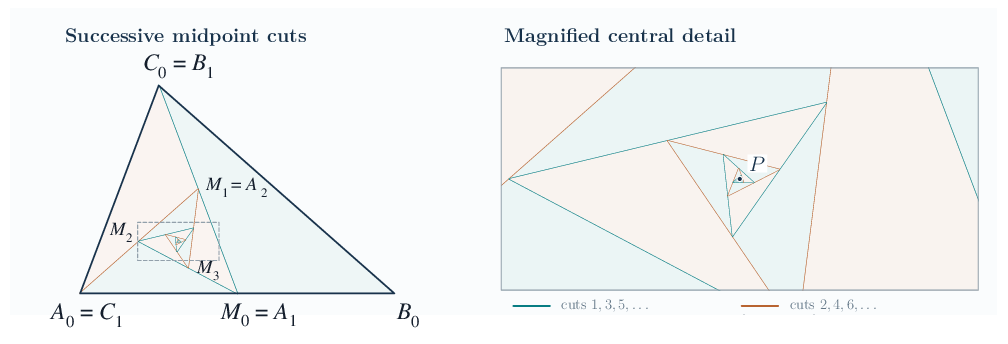}
\caption{Positions of the isosceles triangular bases $A_nB_nC_n$ of degenerating tetrahedra $T_n$ in the plane $z=0$ during the refinement recurrence process.}
\label{fig:basespiral}
\end{figure}

To describe the recurrence visible in Figure~\ref{fig:basespiral}, let
$A_nB_nC_n$ denote the successive isosceles triangular bases of $T_n$, $n=0,1,2,\ldots$, and set
\[
M_n=\frac{A_n+B_n}{2}.
\]
After one two-step recurrence, the relabelling of the base vertices is
\[
(A_{n+1},B_{n+1},C_{n+1})=(M_n,C_n,A_n).
\]
The point
\[
P_n:=\frac{2A_n+B_n+C_n}{4}
\]
is fixed by this recurrence. Indeed,
\[
P_{n+1}=\frac{2M_n+C_n+A_n}{4}=P_n=P_0
=\left(\frac{5}{16},\frac{\sqrt7}{16},0\right).
\]
Moreover,
\[
\operatorname{diam}(A_nB_nC_n)
=2^{-n/2}\operatorname{diam}(A_0B_0C_0)\to0.
\]
After relabelling, reflection and uniform scaling, the base-triangle spiral for the family $T(t)$ coincides with the corresponding spiral for the family $E(a)$.

For the family $T(t)$, \eqref{eq:edgeratio} gives a uniform lower
bound for all six recurrent edge lengths relative to the diameter. No pair of vertices
coalesces after diameter normalization. Instead,
\[
D\to \frac{A+B}{2}
\]
and the four vertices of $T(t)$ become almost coplanar, with the face angle $\angle ADB$ tending to $\pi$.

\section{Comparison with the original two-step LEB counterexample}

\begin{figure}[htbp]
\centering
\includegraphics[width=8.008cm]{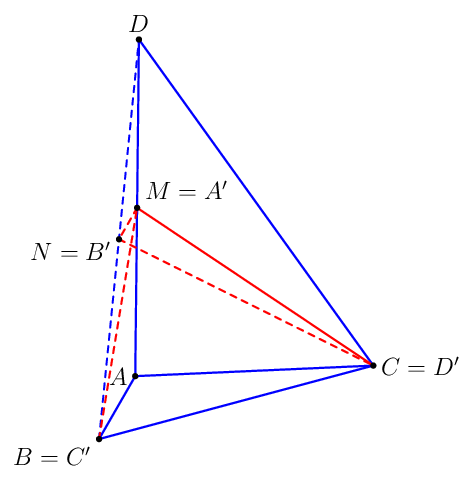}
\caption{The tetrahedron $ABCD$, its child $MBCD$, and its grandchild $MBCN$, where $M$ and $N$ are the midpoints of $AD$ and $BD$, respectively. After two bisections, $AB:A'B'=2$, whereas the ratio of the longest edges is
$AD:A'D'=2\sqrt{(2+a)/(4+a)}\to\sqrt2$ as $a\to0$. Repeated cycles therefore yield an infinite sequence of degenerating tetrahedra.}
\label{fig:Ea}
\end{figure}

The first explicit counterexample for unrestricted tetrahedral longest-edge bisection
\cite{Korotov2026LEB} is based on another one-parameter family
\[
E(a)=\operatorname{conv}\{A,B,C,D\},\qquad 0<a\le 4,
\]
with
\[
A=(0,0,a),\qquad B=(0,0,0),\qquad C=(\sqrt a,0,0),
\]
\[
D=\left(\frac{\sqrt a}{2},\frac{\sqrt{7a}}{2},0\right).
\]
Its squared edge lengths, in the order
$(AB^2,AC^2,AD^2,BC^2,BD^2,CD^2)$, are
\begin{equation}\label{eq:Eedges}
\left(a^2,a+a^2,2a+a^2,a,2a,2a\right).
\end{equation}
Thus $AD$ is uniquely longest. After bisecting $AD$ and retaining the prescribed child,
the two edges $BD$ and $CD$ are tied for longest. Choosing $BD$ and performing the
second bisection yields, after relabelling (see Figure~\ref{fig:Ea}), a grandchild congruent to
$E(a/2)$, which we express by the recurrence
\begin{equation}\label{eq:Erec}
E(a)\longmapsto E\left(\frac a2\right).
\end{equation}
Hence both \eqref{eq:Erec} and recurrence \eqref{eq:rec} are closed two-step
constructions in which the shape parameter is halved at each cycle.

There is, however, an important difference in where the large-angle degeneration occurs. In \cite{Korotov2026LEB}, if $O(a)$ denotes the intermediate child after the first bisection, an interior dihedral angle of the recurrent tetrahedra $E(a/2^k)$ tends to zero, whereas an interior dihedral angle of the intermediate tetrahedra $O(a/2^k)$ tends to $\pi$. Thus the exhibited maximum-angle failure in the original construction occurs at the intermediate phase. In the present construction, by contrast, the recurrent tetrahedra $T_n$ themselves have a facial angle tending to $\pi$ by \eqref{eq:anglelimit}.

The geometric mechanisms, however, are different. For $E(a)$ one has
\[
AB=a,\qquad \operatorname{diam}E(a)=\sqrt{a(2+a)},
\]
and therefore
\begin{equation}\label{eq:Eedgeratio}
\frac{AB}{\operatorname{diam}E(a)}
=\sqrt{\frac{a}{2+a}}\longrightarrow0
\qquad (a\to0).
\end{equation}
Equivalently, the isosceles triangular base $BCD$ (see Figure~\ref{fig:basespiral}) has characteristic size $O(\sqrt a)$, whereas the
height from $A$ to the base plane is $AB=a=O(a)$. Thus the height-to-base ratio is
$O(\sqrt a)$. After normalization by the diameter, the vertices $A$ and $B$ coalesce.
The degeneration is therefore accompanied by a vanishing edge ratio.

In the classical taxonomy of degenerate tetrahedra used by Edelsbrunner and collaborators \cite{ChengEtAl2000,Edelsbrunner2000} (see also \cite[p.~32]{BrandtsKorotovKrizek2020}), tetrahedra of type $E(a)$ degenerate to wedge elements, whereas tetrahedra of type $T(t)$ degenerate to spade elements (cf. Figures~\ref{fig:Tt} and~\ref{fig:Ea}).

For comparison, the principal features are summarized in Table~\ref{tab:comparison}. Notice that the assignment in \eqref{eq:Erec} is exactly $E(a/2)$, whereas \eqref{eq:rec} carries a constant similarity factor $1/\sqrt2$.
\begin{table}[htbp]
\centering
\caption{Comparison of the two degeneration mechanisms.}
\label{tab:comparison}
\small
\setlength{\tabcolsep}{4pt}
\renewcommand{\arraystretch}{1.22}
\begin{tabular}{@{}p{0.31\textwidth}p{0.31\textwidth}p{0.31\textwidth}@{}}
\hline
 & Tetrahedron $E(a)$ & Tetrahedron $T(t)$\\
\hline
Two-step recurrence & $E(a)\mapsto E(a/2)$ & $T(t)\mapsto 2^{-1/2}T(t/2)$\\
Parameter law & $a\mapsto a/2$ & $t\mapsto t/2$\\
Location of longest-edge tie & After first bisection & Before first bisection\\
Diameter decay & Yes & Yes\\
$\min |e|/\operatorname{diam}$ & $\to0$ & $>1/2$ at recurrent states\\
Limiting geometry & $A$ and $B$ coalesce & $D\to(A+B)/2$\\
Large-angle phase & Intermediate $O(a)$ states & Recurrent $T(t)$ states\\
Main recurrent degeneration & Wedge/minimum-angle collapse & Spade/maximum-angle collapse\\
\hline
\end{tabular}
\end{table}

\section{Final remarks}

Degenerating tetrahedra produced by repeated subdivision are usual in three-dimensional finite element geometry. Zhang studied successive red subdivisions of tetrahedra in connection with multigrid methods \cite{Zhang1995}. A particular degenerating sequence associated with these refinements is now commonly referred to as the Zhang tetrahedra. Its angle degeneration, including a face angle and a dihedral angle tending to $\pi$, was analyzed in \cite{KorotovKrizek2021,KorotovKrizekKucera2022}. Moreover, the ratio of the shortest edge to the diameter tends to zero.

The present construction uses only classical longest-edge midpoint bisection and is governed by the two-step recurrence \eqref{eq:rec}. The original family $E(a)$ from \cite{Korotov2026LEB} already yields both small- and large-angle failures along its full two-phase branch, but the two failures occur in different phases: the recurrent $E$-states have the wedge/minimum-angle degeneration, while the exhibited angle tending to $\pi$ occurs in the intermediate $O$-states. The present family isolates a different phenomenon: the recurrent $T$-states themselves have a facial angle tending to $\pi$, and all six of their edge lengths remain uniformly comparable with the diameter. Generalized bisection of simplices was studied by Horst \cite{Horst1997}, and a recent dynamical study of similarity-class orbits generated by tetrahedral LEB is given in \cite{MichaudKorotov2026}. Independently, Adiprasito, Kalmanovich, and Solomon studied LEB through projective shape dynamics and established degenerating orbits in dimension three, together with stronger higher-dimensional results \cite{AdiprasitoKalmanovichSolomon2026}.

A complementary pathology occurs for the largest-dihedral-angle bisection (LAB) algorithm. In the counterexample of Korotov and Michaud \cite{KorotovMichaud2026LAB}, a nested branch collapses onto a fixed unit edge: the selected dihedral angle is uniquely largest at every step, the diameter does not tend to zero, and the diameter-to-inradius ratio diverges. In the present LEB construction, by contrast, the diameters tend to zero, while recurrence \eqref{eq:rec} drives the tetrahedra toward a planar spade degeneration with a facial angle tending to $\pi$. Thus LAB exhibits edge stagnation, whereas the present LEB example exhibits maximum-angle degeneration with diameter decay.

\section*{Statements and Declarations}

\noindent\textbf{Funding.} The work of M. K\v{r}\'i\v{z}ek was supported by grant no. 24-10586S of the Czech Science Foundation and by the Czech Academy of Sciences (RVO 67985840).

\noindent\textbf{Competing interests.} The authors declare that they have no competing interests.

\noindent\textbf{Author contributions.} Both authors contributed equally to all aspects of this work. Both authors read and approved the final manuscript.

\noindent\textbf{Data availability.} This work is theoretical; no datasets were generated or analysed.

\noindent\textbf{Use of generative AI.} No AI tools were used. The authors are responsible for all the mathematical results and the final text of the paper.


\begin{thebibliography}{99}

\bibitem{AdiprasitoKalmanovichSolomon2026}
K.A.~Adiprasito, D.~Kalmanovich and Y.~Solomon,
\newblock Degenerating orbits of the longest edge bisection process,
\newblock arXiv:2609.08846, 2026.
\newblock DOI: 10.48550/arXiv.2609.08846.

\bibitem{BrandtsKorotovKrizek2020}
J.~Brandts, S.~Korotov and M.~K\v{r}\'i\v{z}ek,
\newblock \emph{Simplicial Partitions with Applications to the Finite Element Method},
\newblock Springer Monographs in Mathematics, Springer, Cham, 2020.
\newblock DOI: 10.1007/978-3-030-55677-8.

\bibitem{ChengEtAl2000}
S.-W.~Cheng, T.K.~Dey, H.~Edelsbrunner, M.A.~Facello and S.-H.~Teng,
\newblock Sliver exudation,
\newblock \emph{J. ACM} \textbf{47} (2000) 883--904.
\newblock DOI: 10.1145/355483.355487.

\bibitem{Edelsbrunner2000}
H.~Edelsbrunner,
\newblock Triangulations and meshes in computational geometry,
\newblock \emph{Acta Numer.} \textbf{9} (2000) 133--213.
\newblock DOI: 10.1017/S0962492900001331.

\bibitem{HannukainenKorotovKrizek2010}
A.~Hannukainen, S.~Korotov and M.~K\v{r}\'i\v{z}ek,
\newblock On global and local mesh refinements by a generalized conforming bisection algorithm,
\newblock \emph{J. Comput. Appl. Math.} \textbf{235} (2010) 419--436.
\newblock DOI: 10.1016/j.cam.2010.05.046.

\bibitem{Horst1997}
R.~Horst,
\newblock On generalized bisection of $n$-simplices,
\newblock \emph{Math. Comp.} \textbf{66} (1997) 691--698.
\newblock DOI: 10.1090/S0025-5718-97-00809-0.

\bibitem{Korotov2026LEB}
S.~Korotov,
\newblock The longest-edge bisection algorithm may produce degenerating tetrahedra,
\newblock \emph{Appl. Math.} (to appear).
\newblock DOI: 10.48550/arXiv.2608.23139.

\bibitem{KorotovKrizek2021}
S.~Korotov and M.~K\v{r}\'i\v{z}ek,
\newblock On degenerating tetrahedra resulting from red refinements of tetrahedral partitions,
\newblock \emph{Numer. Anal. Appl.} \textbf{14} (2021) 335--342.
\newblock DOI: 10.1134/S1995423921040030.

\bibitem{KorotovKrizek2025}
S.~Korotov and M.~K\v{r}\'i\v{z}ek,
\newblock On min/max angle conditions for simplices in arbitrary space dimension,
\newblock \emph{J. Geom. Graph.} \textbf{29} (2025) 101--106.

\bibitem{KorotovKrizekKucera2022}
S.~Korotov, M.~K\v{r}\'i\v{z}ek and V.~Ku\v{c}era,
\newblock On degenerating finite element tetrahedral partitions,
\newblock \emph{Numer. Math.} \textbf{152} (2022) 307--329.
\newblock DOI: 10.1007/s00211-022-01317-9.

\bibitem{KorotovMichaud2026LAB}
S.~Korotov and J.~Michaud,
\newblock Largest-dihedral-angle bisection algorithm does not preserve mesh regularity for tetrahedral partitions,
\newblock arXiv:2609.18788, 2026.
\newblock DOI: 10.48550/arXiv.2609.18788.

\bibitem{MichaudKorotov2026}
J.~Michaud and S.~Korotov,
\newblock On the orbits of similarity classes of tetrahedra generated by the longest-edge bisection algorithm,
\newblock \emph{Appl. Math.} \textbf{71} (2026) 137--162.
\newblock DOI: 10.21136/AM.2026.0277-25.

\bibitem{Zhang1995}
S.~Zhang,
\newblock Successive subdivisions of tetrahedra and multigrid methods on tetrahedral meshes,
\newblock \emph{Houston J. Math.} \textbf{21} (1995) 541--556.

\end{thebibliography}
\end{document}